\documentclass[11pt]{amsart}
\usepackage{amsmath,amsthm}
\usepackage{amstext,amsfonts,bm,amssymb}
\usepackage{graphics,graphicx} 
\usepackage{geometry}
\usepackage{float}
\usepackage{color}
\usepackage{verbatim}

\IfFileExists{gastex.sty}{\usepackage{gastex}}{}

\theoremstyle{plain}
\newtheorem{theorem}{Theorem}

\newtheorem{Lem}{Lemma}

\theoremstyle{remark}
\newtheorem{remark}{Remark}

\allowdisplaybreaks 

\begin{document} 

\title{Prime numbers and numerical semigroups of arithmetic progressions} 

\author{Takao Komatsu}
\address{Department of Mathematics, Institute of Science Tokyo, Meguro-ku, Tokyo 152-8551, Japan} 
\email{komatsu.t.al@m.titech.ac.jp;\,komatsu@zstu.edu.cn}

\author{Kyunghwan Song}
\address{Department of Mathematics, Jeju National University, 102 Jejudaehakro Jeju, 63243, Republic of Korea} 
\email{khsong@jejunu.ac.kr} 

\date{
}

\begin{abstract} 
Let $a\ge 2$ be a fixed integer and let $d$ be a positive integer with $\gcd(a,d)=1$. Let
$A=\{a,a+d,\dots,a+(a-1)d\}$. 
Denote by $g(A)$ the Frobenius number of the numerical semigroup $S(A)$
generated by $A$. Let $\pi_{a,d}$ be the number of primes $p\le g(A)$
belonging to $S(A)$.    
We prove that
\[
\lim_{\substack{d\to\infty\\(a,d)=1}}\frac{\pi_{a,d}}{\pi(g(A))}=\frac{a-2}{2(a-1)}.
\]
The argument relies on the explicit description of the Ap\'{e}ry set of $S(A)$
with respect to $a$ and on the prime number theorem for arithmetic progressions. 
It is worth noting that, in the case of two variables, this ratio is known to be $1/2$ as the smaller generator tends to infinity, and analogous results have been studied in cases involving three variables. 
\end{abstract}


\maketitle

\section{Introduction}\label{sec:1}

For positive integers $a_1<\dots<a_k$ with $\gcd(a_1,\dots,a_k)=1$, the set
\[
S(a_1,\dots,a_k)=\{a_1x_1+\dots+a_kx_k:\ x_1,\dots,x_k\in\mathbb Z_{\ge0}\}
\]
is a numerical semigroup. Its largest nonmember is the \emph{Frobenius number},
denoted by $g(a_1,\dots,a_k)$. Write $\pi(t)$ for the prime-counting function
and, for a numerical semigroup $S$, set
\[
\pi_S=\#\{p\in S:\ p\text{ prime},\ p\le g(S)\}.
\]

For two elements, Ram\'{i}rez Alfons\'{i}n and Ska\l ba \cite{RAS}
conjectured that if $\gcd(a,b)=1$ and $1<a<b$, then
\[
\pi_{S(a,b)}\sim\frac{\pi(g(a,b))}{2}\qquad(a\to\infty).
\]
Ding \cite{Ding} proved the conjecture for almost all coprime pairs, and Ding, Zhai and Zhao
\cite{DZZ} subsequently established it in full generality by means of the Hardy--Littlewood circle method.  
For three elements, specifically the triplets of triangular numbers, Fibonacci numbers, or sequences of repunits, it has been shown that this ratio is $1/2$ (see \cite{KS1,KS2,KS3}). 
In contrast to the two-generator asymptotic regime just described, this paper fixes the smallest generator and lets the common difference tend to infinity. In this regime the ratio converges to a value other than $1/2$.   

This paper studies the distribution of prime numbers in the numerical semigroup generated by a finite arithmetic progression with initial term $a$, common difference $d$, and length $a$. 
For positive integers $a$ and $d$ with $a\ge 2$ and $\gcd(a,d)=1$, consider the set 
\[
A=\{a,a+d,\dots,a+(a-1)d\}.
\]
According to Selmer \cite[(3.9)]{Selmer}, its Frobenius number is
\[
g(A)=g\bigl(a,a+d,\dots,a+(a-1)d\bigr)=a\Bigl\lfloor\frac{a-2}{a-1}\Bigr\rfloor+(a-1)d=(a-1)d\,.
\] 
For $a\ge3$, put $A'=\{a,a+d,\dots,a+(a-2)d\}$. Note that
\[
g(A')=a\Bigl\lfloor\frac{a-2}{a-2}\Bigr\rfloor+(a-1)d=a+(a-1)d\,.
\]
Hence, the largest term $a+(a-1)d$ plays a distinguished role. On the other hand, any term $a+rd$ ($r\ge a$) belongs to $S(A)$: writing $r=qa+j$ with $0\le j<a$, we have $a+rd=qd\,a+(a+jd)$. Namely, $\{a,a+d,\dots,a+(a-1)d\}$ forms the minimal generating set, as also follows from the proof of Lemma~\ref{lem:Apery}.   
Let
\[
\pi_{a,d}=\#\{p\text{ prime}:\ p\le g(A),\ p\in S(A)\}\,.
\]
We shall prove that 

\begin{theorem}\label{th:main}
Let $a\ge2$ be fixed. As $d\to\infty$ through positive integers such that $\gcd(a,d)=1$, we have
\begin{equation}
\lim_{\substack{d\to\infty\\(a,d)=1}}\frac{\pi_{a,d}}{\pi(g(A))}=\frac{a-2}{2(a-1)}\,.
\end{equation}
\end{theorem}

For fixed $a\ge3$, Chen and Zhu \cite{ChenZhu} established the same
limiting ratio for the two-generator numerical semigroup
$T=\langle a,a+d\rangle$ as $d\to\infty$ with $\gcd(a,d)=1$.
This result was extended to generalized Frobenius numbers in \cite{DKL}.
In fact, $T\subseteq S(A)$, and the least elements congruent to $jd$
modulo $a$, for $1\le j\le a-1$, are $j(a+d)$ in $T$ and
$a+jd$ in $S(A)$ (see Lemma~\ref{lem:Apery}). Hence
\[
\#(S(A)\setminus T)=\sum_{j=1}^{a-1}(j-1)
=\frac{(a-1)(a-2)}{2},
\qquad
g(T)-g(A)=a(a-2).
\]
Both quantities are independent of $d$. Thus
$\pi_{a,d}=\pi_T+O_a(1)$ and
$\pi(g(A))=\pi(g(T))+O_a(1)$, so the limit in
Theorem~\ref{th:main} also follows from the two-generator result.
The argument below provides a direct proof using the explicit
Ap\'{e}ry set of $S(A)$, together with a quantitative error estimate.

Our purpose is to give a short, self-contained proof of Theorem \ref{th:main}.

\section{The Ap\'{e}ry set}

Let $S$ be a numerical semigroup and $m\in S$ a nonzero element.
The \emph{Ap\'{e}ry set} of $S$ with respect to $m$ is
\[
\operatorname{Ap}(S,m)=\{w(0),w(1),\dots,w(m-1)\},
\]
where $w(j)$ is the smallest element of $S$ congruent to $j$ modulo $m$.
A basic fact (see e.g.\ Rosales and Garc\'{i}a-S\'{a}nchez 
\cite[Lemma~2.4]{RG}) is that for $0\le n\le g(S)$,
\begin{equation}\label{eq:Apery-criterion}
n\in S\iff n\ge w(n\bmod m).
\end{equation}

\begin{Lem}\label{lem:Apery}
Let $a\ge2$ and $d\ge1$ with $\gcd(a,d)=1$, and let $S=S\bigl(a,a+d,\dots,a+(a-1)d\bigr)$.
Then
\[
\operatorname{Ap}(S,a)=\{0,\ a+d,\ a+2d,\ \dots,\ a+(a-1)d\}.
\]
Consequently $g(S)=(a-1)d$.
\end{Lem}

\begin{proof}
Since $\gcd(a,d)=1$, the numbers $a+jd$ $(0\le j\le a-1)$ are pairwise incongruent modulo $a$. Any $s\in S$ can be written as $s=ta+Id$ for nonnegative integers $t,I$ satisfying $0\le I\le t(a-1)$. If $s\equiv jd\pmod a$ with $1\le j\le a-1$, then $I\equiv j\pmod a$, so $I\ge j$ and $t\ge1$. Thus $s\ge a+jd$. Since $a+jd\in S$, it is the smallest element of $S$ in its residue class. In residue class zero, the smallest element is $0$.

Moreover, $a+jd$ cannot be a sum of at least two generators because the same argument would give $s\ge2a+jd$. The generator $a$ is also indecomposable, being the smallest positive element. This proves that $A$ is minimal. The largest Ap\'{e}ry element is $a+(a-1)d$, so the Frobenius number equals $a+(a-1)d-a=(a-1)d$ by the general formula $g(S)=\max\operatorname{Ap}(S,a)-a$.
\end{proof} 

\section{Proof of Theorem \ref{th:main}.}

Henceforth $a$ is fixed, $\gcd(a,d)=1$. 

\begin{Lem}\label{lem:primes-in-S}
Let $a\ge2$, $d\ge1$ and $\gcd(a,d)=1$. A prime $p\le (a-1)d$ belongs to
$S(A)$ if and only if $p=a$, or there is an integer $j$ with $1\le j\le a-1$ such that
\[
p\equiv jd\pmod a\qquad\text{and}\qquad p\ge a+jd.
\]
\end{Lem}

\begin{proof}
The Ap\'{e}ry set with respect to $a$ is $\{0,a+d,a+2d,\ldots,a+(a-1)d\}$. Since $\gcd(a,d)=1$, the residue classes $jd\pmod a$ for $1\le j\le a-1$ are distinct and nonzero. 
The Ap\'{e}ry criterion therefore gives the stated equivalence for the nonzero residue classes. In residue class $0$, the only possible prime is $a$ itself, which belongs to the semigroup since it is a generator. 
\end{proof}

\begin{proof}[Proof of Theorem \ref{th:main}]  
If $a=2$, then $A=\{2,2+d\}$ and $g(A)=d$. For $d\ge3$ the only prime in $S(A)$ not exceeding $d$ is $2$, so the ratio tends to zero. Hence assume $a>2$.

We invoke the prime number theorem for arithmetic progressions with a fixed modulus; see, for instance, Montgomery and Vaughan \cite[11.3]{MontgomeryVaughan2006}. For $1\le j\le a-2$ and $d\ge a$, consider
$$
\pi((a-1)d;a,jd)-\pi(a+jd-1;a,jd)\,,
$$
where $\pi(x;q,r)$ denotes the number of primes $p\le x$ satisfying $p\equiv r\pmod q$. The lower endpoint is included by subtracting the count at $a+jd-1$. The class $j=a-1$ contributes no primes because $a+(a-1)d>g(A)$, and the possible prime $p=a$ contributes at most one.

Assume that $\gcd(a,d)=1$. If $\gcd(j,a)>1$, then every prime in the residue class $jd\pmod a$ must divide $a$, and hence the corresponding contribution is $O_a(1)$. If $\gcd(j,a)=1$, the prime number theorem for arithmetic progressions yields 
\begin{align*}
&\pi((a-1)d;a,jd)-\pi(a+jd-1;a,jd)\\
&\quad=
\frac{\operatorname{Li}((a-1)d)
-\operatorname{Li}(a+jd-1)}{\varphi(a)}
+O_a\left(\frac{d}{(\log d)^2}\right)\\
&\quad=
\frac{(a-1-j)d-a+1}{\varphi(a)\log d}
+O_a\left(\frac{d}{(\log d)^2}\right)\\
&\quad=
\frac{a-1-j}{\varphi(a)}
\frac{d}{\log d}
+O_a\left(\frac{d}{(\log d)^2}\right)\,,
\end{align*} 
where $\operatorname{Li}(x)=\int_2^x\frac{dt}{\log t}$.  
Since $a$ is fixed and $1\le j\le a-2$, we have
$\log t=\log d+O_a(1)$ uniformly for
$a+jd-1\le t\le(a-1)d$. Hence
\[
\frac{1}{\log t}
=\frac{1}{\log d}
+O_a\left(\frac{1}{\log^2d}\right),
\]
which gives the second equality by integration over
$[a+jd-1,(a-1)d]$.
See also \cite[Lemma 3]{DKL} or \cite[Chapter 22]{Davenport}.  
More precisely, for $d\ge a$, Lemma~\ref{lem:primes-in-S} gives
\begin{align*}
\pi_{a,d}
&=\mathbf{1}_{\{a\text{ is prime},\,a\le g(A)\}}\\
&\quad +\sum_{\substack{1\le j\le a-2\\(j,a)=1}}
\bigl(\pi(g(A);a,jd)-\pi(a+jd-1;a,jd)\bigr),
\end{align*}
where $\mathbf{1}$ denotes the indicator function. Indeed, in any
nonzero residue class $jd\pmod a$ with $(j,a)>1$, a prime must
be a proper prime divisor of $a$. Such a prime is smaller than $a$
and hence cannot belong to $S(A)$.
Summing over $j$ coprime to $a$, including the zero leading term for $j=a-1$, and absorbing the other contributions of at most $O_a(1)$ into the error term, yields 
\[
\pi_{a,d}
=\frac{d}{\varphi(a)\log d}
\sum_{\substack{1\le j\le a-1\\(j,a)=1}}(a-1-j)+O_a\!\left(\frac{d}{\log^2 d}\right).
\]
For $a>2$, the reduced residues modulo $a$ pair as $j$ and $a-j$, so their sum is $a\varphi(a)/2$. Thus, 
\[
\sum_{\substack{1\le j\le a-1\\(j,a)=1}}(a-1-j)
=(a-1)\varphi(a)-\frac{a\varphi(a)}2
=\frac{(a-2)\varphi(a)}2\,.
\]
It follows that
\[
\pi_{a,d}=\frac{a-2}{2}\frac{d}{\log d}+O_a\!\left(\frac{d}{\log^2 d}\right)\,.
\]
Since $\pi((a-1)d)\sim (a-1)d/\log d$ and $g(A)=(a-1)d$,
we obtain
\[
\frac{\pi_{a,d}}{\pi(g(A))}\longrightarrow
\frac{a-2}{2(a-1)},
\]
as claimed.
\end{proof}

\begin{remark}
The same argument gives the more precise formula 
\[
\pi_{a,d}=\frac{a-2}{2}\frac{d}{\log d}+O_a\!\Bigl(\frac{d}{\log^2 d}\Bigr),
\]
upon using the expansion $\operatorname{Li}(x)=x/\log x+x/\log^2x+O(x/\log^3x)$. This estimate also holds for $a=2$, since $\pi_{2,d}=1$ for $d\ge3$.
\end{remark}

\noindent 
{\bf Examples.}  
For smaller $a$, we get for $d\to\infty$ 
\begin{align*}
\frac{\pi_{2,d}}{\pi(d)}&\longrightarrow 0\,,\qquad 
\frac{\pi_{3,d}}{\pi(2 d)}\longrightarrow\frac{1}{4}\,,\qquad 
\frac{\pi_{4,d}}{\pi(3 d)}\longrightarrow\frac{1}{3}\,,\\ 
\frac{\pi_{5,d}}{\pi(4 d)}&\longrightarrow\frac{3}{8}\,,\qquad 
\frac{\pi_{6,d}}{\pi(5 d)}\longrightarrow\frac{2}{5}\,,\qquad 
\frac{\pi_{7,d}}{\pi(6 d)}\longrightarrow\frac{5}{12}\,.
\end{align*}


\section*{Acknowledgement}  

This work was partly done when the first-named author visited the second-named author's university in December 2026. We are grateful to Jeju National University for their support and hospitality.

\end{document}